\documentclass[a4paper,10pt]{article}
\pdfoutput=1
\usepackage{hyperref}
\hypersetup{hypertexnames = false, bookmarksdepth = 2, bookmarksopen = true, colorlinks, linkcolor = black, citecolor = black, urlcolor = black, pdfstartview={XYZ null null 1}}

\usepackage{amsfonts}
\usepackage[fleqn, leqno]{amsmath}
\usepackage{amsthm}

\usepackage{zref-clever}
\zcsetup{cap}
\zcsetup{noabbrev}
\newcommand{\cref}[1]{\zcref{#1}}
\newcommand{\Cref}[1]{\zcref[S]{#1}}

\usepackage{booktabs}
\usepackage{colonequals}
\usepackage{enumitem}
\usepackage{fullpage}
\usepackage{mathtools}
\usepackage{needspace}
\usepackage{parskip}
\usepackage{thmtools}
\usepackage{tikz-cd}
\usepackage{xparse}
\usepackage{xpatch}
\usepackage{xspace}

\usepackage[utf8]{inputenc}
\usepackage[T1]{fontenc}
\usepackage{libertine}
\usepackage[libertine]{newtxmath}
\usepackage[scaled=0.83]{beramono}
\usepackage{eucal}
\usepackage{microtype}
\usepackage{gitinfo2}

\usepackage[backend=biber, maxbibnames=99, datamodel=mrnumber, sortcites]{biblatex}

\DeclareFieldFormat{mrnumber}{%
  MR\addcolon\space
  \ifhyperref
    {\href{http://www.ams.org/mathscinet-getitem?mr=#1}{\nolinkurl{#1}}}
    {\nolinkurl{#1}}}

\renewbibmacro*{doi+eprint+url}{%
  \iftoggle{bbx:doi}
    {\printfield{doi}}
    {}%
  \newunit\newblock
  \printfield{mrnumber}%
  \newunit\newblock
  \iftoggle{bbx:eprint}
    {\usebibmacro{eprint}}
    {}%
  \newunit\newblock
  \iftoggle{bbx:url}
    {\usebibmacro{url+urldate}}
    {}}

\DeclareSourcemap{
  \maps[datatype=bibtex]{
    \map{
      \step[fieldset=issn, null]
    }
    \map{
      \step[fieldsource=url, match=\regexp{numdam\.org}, final]
      \step[fieldset=url, null]
    }
  }
}
\xpretobibmacro{bib+doi+url}
  {\iffieldundef{doi}
     {}
     {\clearfield{url}}}
  {}{}

\xpretobibmacro{cite+doi+url}
  {\iffieldundef{doi}
     {}
     {\clearfield{url}}}
  {}{}

\let\originalbigwedge\bigwedge
\renewcommand{\bigwedge}{%
  \mathop{%
    \mathchoice
      {\textstyle\originalbigwedge}
      {\textstyle\originalbigwedge}
      {\scriptstyle\originalbigwedge}
      {\scriptscriptstyle\originalbigwedge}%
  }\nolimits
}

\makeatletter
\renewcommand\thmt@autorefsetup{%
  \@xa\def\csname\thmt@envname autorefname\@xa\endcsname\@xa{\thmt@thmname}%
}
\patchcmd\@thm
  {\@topsepadd \thm@postskip}
  {\advance\thm@postskip-\parskip \@topsepadd \thm@postskip}
  {}{\typeout{Couldn't patch \string\@thm for parskip}}
\AddToHook{env/proof/end}{\advance\@topsepadd-\parskip}
\makeatother

\declaretheoremstyle[spaceabove = 3pt, spacebelow = 3pt, bodyfont = \itshape]{theorem}
\declaretheoremstyle[spaceabove = 3pt, spacebelow = 3pt]{remark}

\declaretheorem[style=theorem]{theorem}
\declaretheorem[style=theorem, sibling=theorem]{corollary}
\declaretheorem[style=theorem, sibling=theorem]{lemma}
\declaretheorem[style=theorem, sibling=theorem]{proposition}

\declaretheorem[style=remark, sibling=theorem]{definition}

\declaretheorem[style=remark, sibling=theorem]{remark}

\declaretheorem[style=theorem, numberwithin=section, title=Theorem]{alphatheorem}

\AddToHook{env/theorem/begin}{\zcsetup{countertype={theorem=theorem}}}
\AddToHook{env/corollary/begin}{\zcsetup{countertype={theorem=corollary}}}
\AddToHook{env/lemma/begin}{\zcsetup{countertype={theorem=lemma}}}
\AddToHook{env/proposition/begin}{\zcsetup{countertype={theorem=proposition}}}
\AddToHook{env/definition/begin}{\zcsetup{countertype={theorem=definition}}}
\AddToHook{env/example/begin}{\zcsetup{countertype={theorem=example}}}
\AddToHook{env/remark/begin}{\zcsetup{countertype={theorem=remark}}}
\AddToHook{env/alphatheorem/begin}{\zcsetup{countertype={alphatheorem=alphatheorem}}}
\AddToHook{env/alphaconjecture/begin}{\zcsetup{countertype={alphatheorem=alphaconjecture}}}
\AddToHook{env/alphacorollary/begin}{\zcsetup{countertype={alphatheorem=alphacorollary}}}
\AddToHook{env/alphaproposition/begin}{\zcsetup{countertype={alphatheorem=alphaproposition}}}

\zcRefTypeSetup{alphatheorem}{Name-sg=Theorem,name-sg=theorem,Name-pl=Theorems,name-pl=theorems}
\zcRefTypeSetup{alphaconjecture}{Name-sg=Conjecture,name-sg=conjecture,Name-pl=Conjectures,name-pl=conjectures}
\zcRefTypeSetup{alphacorollary}{Name-sg=Corollary,name-sg=corollary,Name-pl=Corollaries,name-pl=corollaries}
\zcRefTypeSetup{alphaproposition}{Name-sg=Proposition,name-sg=proposition,Name-pl=Propositions,name-pl=propositions}

\zcRefTypeSetup{enumi}{refbounds={,\textup{(},\textup{)},}}

\setlist[enumerate]{label=(\roman*),ref=\roman*,font=\normalfont}

\mathchardef\mhyphen="2D

\newcommand\alt{\mathfrak{A}}
\newcommand\field{\mathbf{k}}
\newcommand\sym{\mathfrak{S}}

\DeclareMathOperator\identity{id}
\DeclareMathOperator\image{im}
\DeclareMathOperator\Mat{Mat}
\DeclareMathOperator\sgn{sgn}

\usepackage{xpatch}

\makeatletter
\patchcmd\blx@bblinput{\blx@blxinit}
                      {\blx@blxinit
                      }{}{\fail}
\makeatother

\title{The generic division algebra of degree~5 has rational center}
\author{Pieter Belmans}

\begin{document}
\maketitle

\begin{abstract}
  We prove that the center of the generic division algebra of degree~5 is rational over an arbitrary field,
  strengthening the 1991 stable rationality theorem of Bessenrodt--Le Bruyn.
  Our proof constructs an explicit rank-26~$\sym_5$-lattice whose multiplicative invariant field is a rational extension of the exterior-square and dual root lattice invariant fields,
  of transcendence degrees~20 and~22, respectively.
  This realizes their known stable comparison with exactly the number of variables supplied by the exterior-square reduction of Lorenz--Reichstein--Rowen--Saltman.
\end{abstract}

\section{Introduction}
\label{section:introduction}
Let~$\field$ be a field and let~$X=(x_{i,j})$ and~$Y=(y_{i,j})$ be generic~$n\times n$ matrices,
whose~$2n^2$ entries are algebraically independent over~$\field$.
Write~$\mathrm{R}(n)$ for the~$\field$-subalgebra of~$\Mat_n(\field[x_{i,j},y_{i,j}\mid1\le i,j\le n])$ generated by~$X$ and~$Y$.
By a theorem of Amitsur, this is an Ore domain.
Its division ring of fractions~$\mathrm{D}(n)$ has dimension~$n^2$ over its center~$\mathrm{Z}(n)$.
The field~$\mathrm{Z}(n)$, called the \emph{center of the generic division algebra} of degree~$n$,
is the main object of study in this paper.

Another description, due to Formanek and Procesi, realizes~$\mathrm{Z}(n)$ as a multiplicative invariant field for~$\sym_n$,
obtained by diagonalizing~$X$ and taking invariants under diagonal conjugation~\cite[Theorem~3]{MR0540954}.
We recall its tensor-square formulation in~\cref{section:setup};
this is the perspective we will use to study~$\mathrm{Z}(n)$.

\paragraph{The rationality problem and a very brief history}
An important question,
raised by Procesi in \cite{MR0224657},
is whether the field~$\mathrm{Z}(n)$ is \emph{rational},
i.e., purely transcendental as an extension of~$\field$.
This was shown by Procesi in 1967 for~$n=2$ \cite[Theorem~II.2.2]{MR0224657},
and by Formanek in 1979 for~$n=3$ \cite{MR0540954}
resp.~in 1980 for~$n=4$ \cite[Theorem~15]{MR0563230}.
In \cite[\S6]{MR0563230}, Formanek expressed that
``there is little cause for optimism'' regarding rationality for~$n\geq 5$,
based on his proof for~$n=4$,
which uses the solvability of~$\sym_4$.
Likewise, Amitsur wrote on \cite[page~17]{MR0685935} (in our notation):
``There are reasons to believe that $\mathrm{Z}(n)$ is not a pure transcendental extension of $\field$ for all $n\geq 5$''.

It was shown by Saltman in 1984 that~$\mathrm{Z}(n)$ is \emph{retract rational} for prime~$n$~\cite[Corollary~5.3]{MR0738167},
i.e., some nonempty open subset~$U$ of a~$\field$-variety with function field~$\mathrm{Z}(n)$ admits~$\field$-morphisms~$U\to V\to U$ whose composite is~$\identity_U$,
where~$V$ is open in affine space.
Using the coprime-degree reduction of Katsylo and Schofield,
one obtains retract rationality whenever~$n$ is squarefree or twice a squarefree number~\cite[Corollary~9.8.5(b)]{MR2131760}.

The last change in the rationality status of any~$\mathrm{Z}(n)$ happened in 1991,
when Bessenrodt--Le Bruyn proved that~$\mathrm{Z}(5)$ and~$\mathrm{Z}(7)$ are \emph{stably rational}~\cite[Theorem~1]{MR1094051},
i.e., for each~$n\in\{5,7\}$ there exists some~$m\geq 1$ such that~$\mathrm{Z}(n)(t_1,\ldots,t_m)$ is rational.
Hence, Le Bruyn's survey of the rationality problem from 1991 \cite{MR1177334}
is still remarkably up-to-date,
see also Formanek's survey \cite{MR1958908}
and the more recent survey by Auel--Brussel--Garibaldi--Vishne \cite[\S5]{MR2785502}.

\paragraph{Main theorem}
In contrast with the pessimism expressed in~\cite{MR0563230,MR0685935}, we will prove the following.
\begin{alphatheorem}
  \label{theorem:main}
  Let~$\field$ be a field.
  The center~$\mathrm{Z}(5)$ of the generic division algebra of degree~5 is rational over~$\field$.
\end{alphatheorem}

\begin{figure}[ht!]
  \centering
  \begin{tikzcd}[column sep=tiny]
    \mathrm{Z}(5) \arrow[d, equals, "\text{Lorenz--Reichstein--Rowen--Saltman}"] \\
    \field(\bigwedge^2A_4)^{\sym_5}(t_1,\ldots,t_{20}) \arrow[rd, dash]
    & & \field(\bigwedge^2A_4)^{\sym_5}(u_1,\ldots,u_r)
    \arrow[rr, equals,
      "{\substack{A_4^{\otimes2}\sim\bigwedge^2A_4\\ \text{Lemire--Lorenz}}}",
    "{\substack{A_4^{\otimes2}\sim A_4^\vee\\ \text{Bessenrodt--Le Bruyn}}}"']
    \arrow[ld, dash]
    & & \field(A_4^\vee)^{\sym_5}(v_1,\ldots,v_{r+2}) \arrow[ld, dash] \\
    & \field(\bigwedge^2A_4)^{\sym_5} \arrow[rd, dash]
    & & \field(A_4^\vee)^{\sym_5} \arrow[ld, dash, "\text{rational}"] \\
    & & \field
  \end{tikzcd}
  \caption{Outline of the situation. $A_4$ is the root lattice, $r\geq 0$, and equality is isomorphism of fields over $\field$}
  \label{figure:setup}
\end{figure}
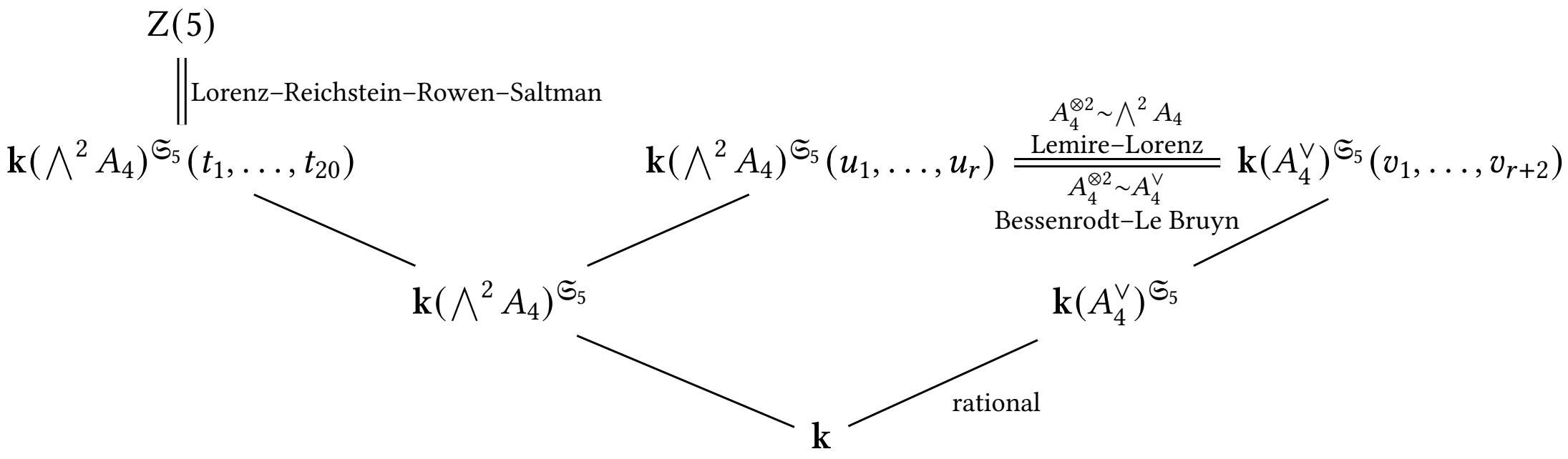

To understand the proof of \cref{theorem:main},
we provide in~\cref{figure:setup} an overview of the field extensions
and their properties that play a role.
The results that underlie this diagram are elaborated in \cref{section:setup}.

The main technical result of this article is that we can take~$r=20$ in the second line of \cref{figure:setup},
as shown by \cref{theorem:comparison},
by exhibiting an explicit rank-26 lattice that makes the comparison explicit.
Thus we obtain that all fields on the second line of~\cref{figure:setup} are isomorphic.
Because the extension~$\field(A_4^\vee)^{\sym_5}/\field$
is rational by a standard fact on symmetric polynomials,
this proves rationality of~$\mathrm{Z}(5)$.

In~\cref{section:setup}, we recall the known reductions and state the comparison theorem.
In~\cref{section:comparison-lattice}, we use triangles and pentagons in~$\mathrm K_5$ to construct the comparison~$\sym_5$-lattice~$C$ in~\cref{definition:comparison-lattice}.
We prove the 2 comparisons of invariant fields in~\cref{section:invariant-field} using explicit coordinates and semilinear descent.
We end with remarks on the case~$n=7$, alternating invariants, and the Formanek--Procesi lattice in~\cref{section:remarks}.

\paragraph{Implications}
The field~$\mathrm{Z}(5)$ appears in many guises,
beyond its descriptions as the center of the generic division algebra and as a multiplicative invariant field recalled above.
In particular,~\cref{theorem:main} proves rationality of the following spaces:
\begin{itemize}
  \item The~$\mathrm{PGL}_5$-quotient~$(\Mat_5\times\Mat_5)/\mathrm{PGL}_5$ for simultaneous conjugation.
    Its function field~$\field(\Mat_5\times\Mat_5)^{\mathrm{PGL}_5}$ is~$\field$-isomorphic to~$\mathrm{Z}(5)$ by Procesi's identification;
    see Lorenz~\cite[\S9.8]{MR2131760}.
    By Procesi's reduction~\cite[Proposition~II.2.3]{MR0224657},
    the same holds for the quotient of the product of~$m$ copies of~$\Mat_5$ by simultaneous conjugation, for every~$m\geq2$.
  \item More generally, nonempty moduli spaces of stable quiver representations whose dimension vector has greatest common divisor~5,
    by Schofield's matrix normal form~\cite[Theorem~6.3]{MR1914089}.
  \item The moduli space of stable rank-5 vector bundles on~$\mathbb P^2_{\mathbb{C}}$ with~$\mathrm{c}_1=0$ and~$\mathrm{c}_2=5$,
    by Le Bruyn~\cite[Theorem~1]{MR0969689}; see also Beauville~\cite[Remark~3.4]{MR1786479}.
  \item The relative degree-5 Picard variety over the space of embedded smooth plane quintics
    (equivalently, the relative Jacobian),
    by Van den Bergh~\cite{MR1029406} and Le Bruyn~\cite[Theorem~2]{MR0969689};
    see Beauville~\cite[Proposition~3.3, Remark~3.4, and Example~3.7]{MR1786479} for these formulations.
  \item The moduli spaces of stable vector bundles of rank~$r$ and degree~$d$ on irreducible rational nodal curves over~$\mathbb{C}$ of arithmetic genus at least~2,
    when~$\gcd(r,d)=5$,
    by Bhosle--Biswas~\cite[Theorems~1.2(1) and~4.5]{MR3169670}.
\end{itemize}

\paragraph{AI disclosure}
The essential ingredient in this article,
the comparison lattice~$C$ introduced in \cref{section:comparison-lattice},
and its properties in \cref{section:invariant-field},
was discovered using an LLM,
as part of a larger project studying the centers of generic division algebras.
The same is true for the proof of~\cref{proposition:alternating-cycle-invariants}.
The exposition reflects the author's own interpretation and explanation of the construction,
whose structure was rather obscured by the LLM's original presentation.
LLMs were also used for copyediting, proofreading, and literature search.

\paragraph{Acknowledgements}
P.B.~was partially supported by NWO (\href{https://doi.org/10.61686/RZKLF82806}{\texttt{doi:10.61686/RZKLF82806}}).

\section{Multiplicative invariants and the comparison theorem}
\label{section:setup}
Throughout the paper,~$\field$ denotes an arbitrary field.

Recall that a~$G$-lattice is a free abelian group of finite rank equipped with an action of a finite group~$G$ \cite[\S1.2]{MR2131760}.
For a~$G$-lattice~$L$, write~$\field(L)=\operatorname{Frac}(\field[L])$ for the fraction field of its group algebra,
with~$G$ acting through~$L$ and trivially on~$\field$.
The fixed field~$\field(L)^G$ is called the \emph{multiplicative invariant field} of~$L$.
For~$\lambda\in L$, write~$\chi^\lambda$ for the corresponding monomial in~$\field[L]$.

We will mostly be working with~$G=\sym_n$ the symmetric group.
In this section we work in slightly greater generality than needed for the proof of~\cref{theorem:main}
and let~$n\geq2$, except for the last paragraph.
Put~$U_n\colonequals\mathbb Z^n$ with its natural~$\sym_n$-action.
We define the root lattice (and its dual) as
\begin{equation}\label{equation:root-lattice}
  A_{n-1}\colonequals\ker\left(\sum\colon U_n\to\mathbb Z\right),
  \qquad
  A_{n-1}^\vee\colonequals\operatorname{Hom}_{\mathbb Z}(A_{n-1},\mathbb Z),
\end{equation}
with the induced~$\sym_n$-actions.

\paragraph{The tensor-square presentation}
The Formanek--Procesi presentation gives~\cite[Theorem~3]{MR0540954}
\begin{equation}
  \label{equation:tensor-square-presentation}
  \mathrm{Z}(n)\cong\field\bigl(A_{n-1}^{\otimes2}\oplus U_n^{\oplus2}\bigr)^{\sym_n}.
\end{equation}
Viewing~$A_{n-1}^{\otimes2}\subseteq U_n^{\otimes2}$ as the lattice of integer~$n\times n$ matrices with vanishing row and column sums,
deleting the diagonal identifies it equivariantly with Bessenrodt and Le Bruyn's directed flow lattice~$G_n$~\cite[equation~(2)]{MR1094051}.

\paragraph{The exterior-square reduction}
The first ingredient in our proof is the following exterior-square reduction \cite[Proposition~4.1(b)]{MR2009442}.
\begin{proposition}[Lorenz--Reichstein--Rowen--Saltman]
  \label{proposition:lrrs}
  Let~$\field$ be a field and let~$n\geq5$ be odd.
  Then~$\mathrm{Z}(n)$ is a rational extension of~$\field(\bigwedge^2 A_{n-1})^{\sym_n}$
  of transcendence degree~$n(n+3)/2$.
\end{proposition}

In particular, for~$n=5$ there is a~$\field$-isomorphism
\begin{equation}\label{equation:exterior-square-reduction}
  \mathrm{Z}(5)\cong\field(\bigwedge^2 A_4)^{\sym_5}(t_1,\ldots,t_{20}),
\end{equation}
where the~$t_i$ are algebraically independent over~$\field(\bigwedge^2 A_4)^{\sym_5}$.

\paragraph{Stable comparison with the dual root lattice}
A \emph{permutation lattice} is a~$G$-lattice with a~$\mathbb Z$-basis permuted by~$G$.
Recall that two~$G$-lattices~$L_1$ and~$L_2$ are \emph{equivalent}, written~$L_1\sim L_2$,
if they embed equivariantly in a common~$G$-lattice with permutation lattices as the two quotients.
Transitivity follows from Colliot-Th\'el\`ene--Sansuc~\cite[Lemme~8]{MR0450280}.
Lorenz calls this \emph{flasque equivalence}~\cite[Lemma~2.7.1(c)]{MR2131760}.

The following is the tensor-square formulation of \cite[Propositions~4 and~5]{MR1094051}.
A simpler argument due to Beneish appears in \cite[Theorems~3.3 and~3.4]{MR1475675}.
It is stated in this form in \cite[Proposition~2.12.2(b)]{MR2131760}.
\begin{proposition}[Bessenrodt--Le Bruyn]
  \label{proposition:bessenrodt-lebruyn}
  For~$n=5,7$, there is an equivalence of~$\sym_n$-lattices
  \begin{equation}\label{equation:tensor-square-dual-root}
    A_{n-1}^{\otimes2}\sim A_{n-1}^\vee.
  \end{equation}
\end{proposition}
For prime~$n>7$, this equivalence fails~\cite[Corollary~1(b)]{MR1094051}.

In a different direction,
Lemire--Lorenz compare the tensor square of the root lattice with its exterior square in \cite[\S3.5, equation~(8)]{MR1790337}.
\begin{proposition}[Lemire--Lorenz]
  \label{proposition:lemire-lorenz}
  For~$n$ odd or~$n=2,4$, there is an equivalence of~$\sym_n$-lattices
  \begin{equation}\label{equation:exterior-square-tensor-square}
    A_{n-1}^{\otimes2}\sim\bigwedge^2 A_{n-1}.
  \end{equation}
\end{proposition}

Note that in the introduction of op.~cit.,
Lemire--Lorenz ask whether~$\field(\bigwedge^2 A_{n-1})^{\sym_n}$ itself is rational over~$\field$,
describing the question as ``rather formidable still''.
In \cref{proposition:alternating-cycle-invariants}, we will prove that the quadratic extension~$\field(\bigwedge^2 A_4)^{\alt_5}$
of~$\field(\bigwedge^2 A_4)^{\sym_5}$ is rational over~$\field$
when~$\sqrt5\in\field$ and~$\operatorname{char}(\field)\notin\{2,3,5\}$.

Combining \cref{proposition:bessenrodt-lebruyn,proposition:lemire-lorenz} gives us the following.
\begin{corollary}
  \label{corollary:comparison}
  Let~$\field$ be a field.
  The~$\sym_5$-lattices~$\bigwedge^2 A_4$ and~$A_4^\vee$ are equivalent,
  and their multiplicative fields are stably isomorphic as~$\sym_5$-fields.
  In particular, there exists an integer~$r\geq0$ and a~$\field$-isomorphism
  \begin{equation}
    \label{equation:stable-comparison}
    \field(\bigwedge^2 A_4)^{\sym_5}(u_1,\ldots,u_r)
    \cong
    \field(A_4^\vee)^{\sym_5}(v_1,\ldots,v_{r+2}),
  \end{equation}
  where the~$u_i$ and the~$v_j$ are algebraically independent over the respective invariant fields.
\end{corollary}

\begin{proof}
  By \cref{proposition:bessenrodt-lebruyn,proposition:lemire-lorenz},
  we have~$\bigwedge^2 A_4\sim A_4^{\otimes2}\sim A_4^\vee$.
  Both~$\bigwedge^2 A_4$ and~$A_4^\vee$ are faithful~$\sym_5$-lattices,
  so their multiplicative fields are stably isomorphic as~$\sym_5$-fields by \cite[\S1.4]{MR1790337}.
  Taking invariants gives a stable~$\field$-isomorphism of their invariant fields.
  Comparing transcendence degrees finishes the proof.
\end{proof}

We need to recall one more standard fact on symmetric polynomials~\cite[Chapitre~VI, \S3.4, Th\'eor\`eme~1]{MR0240238}.
\begin{lemma}
  \label{lemma:dual-root-invariants-rationality}
  Let~$\field$ be a field and let~$n\geq2$.
  Then~$\field(A_{n-1}^\vee)^{\sym_n}$ is rational over~$\field$ of transcendence degree~$n-1$.
\end{lemma}

\paragraph{The comparison theorem and its implication for rationality}
With these reductions in place,
our goal in this paper will be to prove the following theorem.
\begin{theorem}
  \label{theorem:comparison}
  There exists an~$\sym_5$-lattice~$C$ of rank~26,
  for which there exist~$\field$-isomorphisms
  \begin{enumerate}[leftmargin=*]
    \item\label{item:comparison-cut}
      $\field(C)^{\sym_5}\cong\field(A_4^\vee)^{\sym_5}(v_1,\ldots,v_{22})$;
    \item\label{item:comparison-cycle}
      $\field(C)^{\sym_5}\cong\field(\bigwedge^2A_4)^{\sym_5}(u_1,\ldots,u_{20})$.
  \end{enumerate}
\end{theorem}
Here the~$v_j$ and the~$u_i$ are indeterminates over the respective invariant fields.
Assuming \cref{theorem:comparison},
the proof of \cref{theorem:main} is straightforward.
\begin{proof}[Proof of \cref{theorem:main}]
  By \eqref{equation:exterior-square-reduction} and \cref{theorem:comparison},
  the field~$\mathrm{Z}(5)$ is~$\field$-isomorphic to~$\field(A_4^\vee)^{\sym_5}(v_1,\ldots,v_{22})$.
  This field is rational over~$\field$ by \cref{lemma:dual-root-invariants-rationality}.
\end{proof}

We will define the comparison lattice~$C$ in~\cref{definition:comparison-lattice}.
Using explicit coordinates and semilinear descent,
we will prove~\cref{theorem:comparison}\textup{(\ref{item:comparison-cut})} in~\cref{subsection:dual-root-lattice}
and~\cref{theorem:comparison}\textup{(\ref{item:comparison-cycle})} in~\cref{subsection:exterior-square}.

\section{Construction of the comparison lattice}
\label{section:comparison-lattice}
In this section we introduce the comparison lattice~$C$
that appears in \cref{theorem:comparison}.
From now on we specialize to~$n=5$,
and we will write~$U\colonequals U_5$
and~$A\colonequals A_4$.
We will interpret the lattices appearing in \cref{section:setup}
using graph theory,
as this makes defining the comparison lattice more conceptual.

\subsection{The complementary-triangle map}
\label{subsection:lattices}
Consider the complete graph~$\mathrm{K}_5$,
whose automorphism group is~$\sym_5$.
Label the vertices by~$0,\ldots,4$,
giving the corresponding basis~$e_0,\ldots,e_4$ of~$U$.
This allows us to identify~$\bigwedge^2U$ with
the edge lattice:
the edge oriented from~$i$ to~$j$
corresponds to~$e_{ij}\colonequals e_i\wedge e_j$,
and thus~$e_{ji}=-e_{ij}$.
The edge pairing makes~$(e_{ij})_{i<j}$ orthonormal
and gives the~$\sym_5$-equivariant identification
\begin{equation}
  \label{equation:identification-with-dual}
  \bigwedge^2U\cong(\bigwedge^2U)^\vee.
\end{equation}

\paragraph{Cycles and cuts}
Consider the boundary map
\begin{equation}
  \label{equation:boundary}
  \partial\colon\bigwedge^2U\to A:e_{ij}\mapsto e_i-e_j.
\end{equation}
By the identification \eqref{equation:identification-with-dual},
we can write its dual as
\begin{equation}
  \label{equation:dual-boundary}
  \partial^\vee\colon A^\vee\to\bigwedge^2U.
\end{equation}
The following lemma records consequences of Lemire--Lorenz's exact sequence~\cite[Lemma~3.3(iii)]{MR1790337}.
In graph terminology, these 2 sublattices are respectively the integral cycle and cut lattices;
see~\cite[\S1 and \S9, example~2]{MR1478029} for this interpretation.
\begin{lemma}
  \label{lemma:cycles-and-cuts}
  There exist~$\sym_5$-equivariant identifications
  \begin{enumerate}
    \item $\ker\partial=\bigwedge^2A$;
    \item $\image\partial^\vee=\{\sum_{i<j}(a_i-a_j)e_{ij}\mid a_i\in\mathbb{Z}\}\cong A^\vee$.
  \end{enumerate}
  These are both primitive sublattices of~$\bigwedge^2U$,
  and they are each other's integral orthogonal complement
  under the edge pairing.
\end{lemma}

\begin{proof}
  The cited exact sequence and its dual, using~\eqref{equation:identification-with-dual}, are
  \begin{equation}
    \label{equation:cycle-cut-exact-sequences}
    \begin{aligned}
      0&\to\bigwedge^2A\to\bigwedge^2U\overset{\partial}{\to}A\to0,\\
      0&\to A^\vee\overset{\partial^\vee}{\to}\bigwedge^2U\to(\bigwedge^2A)^\vee\to0.
    \end{aligned}
  \end{equation}
  The first gives~(i), and both sublattices are primitive because their quotients are free.
  Dualizing the augmentation sequence identifies~$A^\vee$ with~$U/\mathbb Z(1,\ldots,1)$.
  Thus a class~$\varphi\in A^\vee$ is represented by integers~$a_i$ assigned to the vertices;
  adding the same integer to every~$a_i$ leaves the class unchanged.
  The coefficient of~$e_{ij}$ in~$\partial^\vee(\varphi)$ is~$\varphi(e_i-e_j)=a_i-a_j$, proving~(ii).
  Adjointness makes the image of~$\partial^\vee$ the orthogonal complement of~$\ker\partial$ over~$\mathbb Q$;
  primitivity gives the asserted integral orthogonal complements.
\end{proof}

This allows us to identify~$A^\vee$ with its image under~$\partial^\vee$ in~$\bigwedge^2U$ in what follows.

\paragraph{The complementary-triangle map}
Define the \emph{complementary-triangle map} by
\begin{equation}
  \label{equation:H}
  H\colon\bigwedge^2U\to\bigwedge^2U:e_{ij}\mapsto(-1)^{i+j-1}(e_{ab}+e_{bc}+e_{ca}),
\end{equation}
where for the edge from~$ij$ (with $i<j$)
we consider~$a<b<c$ the~3 vertices complementary to~$ij$.
Equivalently,~$H=\partial_3\circ\star$, where~$\star\colon\bigwedge^2U\to\bigwedge^3U$ is the Hodge star for the standard pairing and orientation~$e_0\wedge\cdots\wedge e_4$,
and~$\partial_3\colon\bigwedge^3U\to\bigwedge^2U$ is the Koszul differential of the augmentation, taking an oriented triangle to its boundary.
The following properties also follow from Farb--Looijenga's constructions~\cite{MR4398237};
see~\cref{remark:farb-looijenga-comparison}.
We will instead give a direct proof here.
\begin{lemma}
  \label{lemma:complementary-triangle-map}
  The map~$H$ from \eqref{equation:H}
  has the following properties:
  \begin{enumerate}
    \item\label{item:triangle-image} $\image H=\bigwedge^2A$;
    \item\label{item:triangle-kernel} $\ker H=A^\vee$;
    \item\label{item:triangle-sign} For every~$g\in\sym_5$,
      we have that~$H\circ g=\sgn(g)(g\circ H)$;
    \item\label{item:triangle-square} $H\circ H=5$ on~$\bigwedge^2A$.
  \end{enumerate}
\end{lemma}

\begin{proof}
  The 6 triangles~$e_{ij}+e_{j4}+e_{4i}=(e_i-e_4)\wedge(e_j-e_4)$ for~$0\leq i<j<4$ form a basis of~$\bigwedge^2A$.
  The images of the 10 basis vectors~$e_{ij}$ under~$H$ are triangle cycles up to sign,
  so~$\image H\subseteq\bigwedge^2A$.
  Conversely, every triangle is complementary to exactly one edge,
  so its cycle occurs up to sign among these images;
  in particular,~$\image H$ contains the 6 basis triangles above, proving~\textup{(\ref{item:triangle-image})}.

  For~$i<j$ and~$k<l$, the coefficient of~$e_{kl}$ in~$H(e_{ij})$ is zero when the edges meet.
  Otherwise, let~$m$ be the remaining vertex;
  the coefficient is the sign of the ordering~$(i,j,k,l,m)$ relative to~$(0,1,2,3,4)$.
  Exchanging the ordered pairs~$(i,j)$ and~$(k,l)$ is an even permutation,
  so the matrix of~$H$ in the basis~$(e_{ij})_{i<j}$ is symmetric.
  Hence~$\ker H=(\image H)^\perp=A^\vee$ by~\cref{lemma:cycles-and-cuts},
  proving~\textup{(\ref{item:triangle-kernel})}.
  Relabelling the vertices by~$g$ multiplies the ordering sign by~$\sgn(g)$,
  with edge orientations accounted for by~$e_{ji}=-e_{ij}$,
  proving~\textup{(\ref{item:triangle-sign})}.

  For~\textup{(\ref{item:triangle-square})}, put~$d_i\colonequals\sum_{j\ne i}e_{ij}\in A^\vee$
  and~$\tau\colonequals e_{01}+e_{12}+e_{20}\in\bigwedge^2A$.
  Note that~$H(e_{34})=\tau$, and that
  \begin{equation}\label{equation:triangle-square-direct}
    H(\tau)=3e_{34}+\sum_{i=0}^2(e_{i3}-e_{i4})=5e_{34}-d_3+d_4.
  \end{equation}
  Since~$H(d_i)=0$ by~\textup{(\ref{item:triangle-kernel})},
  applying~$H$ gives~$(H\circ H)(\tau)=5\tau$.
  The operator~$H\circ H$ is~$\sym_5$-equivariant by~\textup{(\ref{item:triangle-sign})},
  and the translates of~$\tau$ generate~$\bigwedge^2A$, proving~\textup{(\ref{item:triangle-square})}.
\end{proof}

Write~$\sgn$ also for the rank-1 lattice~$\mathbb Z$ with action~$g\cdot1=\sgn(g)1$.
By~\cref{lemma:complementary-triangle-map}, the formulas
\begin{equation}
  \label{equation:H-plus}
  H^+\colon\bigwedge^2U\otimes\sgn\to\bigwedge^2A:a\otimes1\mapsto H(a)
\end{equation}
and
\begin{equation}
  \label{equation:H-minus}
  H^-\colon\bigwedge^2A\to\bigwedge^2U\otimes\sgn:c\mapsto H(c)\otimes1
\end{equation}
define~$\sym_5$-equivariant maps.
For~$c\in\bigwedge^2A$, the definitions and~\cref{lemma:complementary-triangle-map}\textup{(\ref{item:triangle-square})} give
\begin{equation}
  \label{equation:H-plus-minus}
  (H^+\circ H^-)(c)=(H\circ H)(c)=5c.
\end{equation}
These maps will give an equivariant splitting of~$\bigwedge^2A$ off the comparison lattice~$C$ in~\cref{subsection:exterior-square}.

\begin{remark}[The relation with Farb--Looijenga]
  \label{remark:farb-looijenga-comparison}
  Farb and Looijenga use~$\mathrm K_5$ as the dual graph of a singular fibre of the Wiman--Edge pencil.
  Dualizing~$A\hookrightarrow U$ using the standard pairing on~$U$ identifies~$A^\vee$ with~$U/\mathbb Z(1,\ldots,1)$.
  Thus their quotient~$\mathbb Z^5/\mathbb Z$, with~$\mathbb Z$ embedded diagonally, is our~$A^\vee$;
  write~$q\colon U\to A^\vee$ for the quotient map.
  They define~$E_o\subseteq\bigwedge^2A^\vee$ to be generated by the images of the triangle cycles~$e_{ij}+e_{jk}+e_{ki}$~\cite[\S2.1, Definition~$E_o$]{MR4398237}.
  These triangles span~$\bigwedge^2A$.
  Since~$A\cap\mathbb Z(1,\ldots,1)=0$, the restriction~$q|_A$ and its exterior square are injective.
  Thus~$\bigwedge^2q$ induces an integral~$\sym_5$-equivariant isomorphism
  \begin{equation}\label{equation:farb-looijenga-lattice}
    \rho\colon\bigwedge^2A\overset{\sim}{\to}E_o,
    \qquad x\mapsto(\bigwedge^2q)(x).
  \end{equation}
  Up to the choice of overall orientation,~$\rho\circ H$ is the map in the proof of~\cite[Proposition~4.1(2), case of 5 conics]{MR4398237}.
  Its surjectivity and cut-lattice kernel give~\cref{lemma:complementary-triangle-map}\textup{(\ref{item:triangle-image})} and~\textup{(\ref{item:triangle-kernel})}.
  On~$E_o\otimes\mathbb Q$, the restriction of~$H$ corresponds under~$\rho$ to~$I-2X$,
  where~$X$ is the operator of~\cite[Lemma~2.6]{MR4398237}.
  Their relation~$X\circ X=X+I$ gives~$H\circ H=5$ on~$\bigwedge^2A$.
  Conjugation by an odd permutation sends~$X$ to~$I-X$ by~\cite[Lemma~2.8]{MR4398237},
  also recovering~\textup{(\ref{item:triangle-sign})} on~$\bigwedge^2A$.
\end{remark}

\subsection{The comparison lattice}
\label{subsection:pentagon-basis}
We can now construct the comparison lattice~$C$ appearing in~\cref{theorem:comparison}.
We will use the complementary-triangle morphism from~\eqref{equation:H} for this,
but first we need to construct an explicit basis of~$\bigwedge^2A$ for later use.

\paragraph{Pentagon bases}
By a pentagon we mean a Hamiltonian cycle in~$\mathrm K_5$, considered without orientation.
Let~$\mathcal P$ be the set of these pentagons.
Choose an orientation for each~$P\in\mathcal P$ and let~$c_P\in\bigwedge^2A$ be the sum of its 5 oriented edges.
The following lemma records Farb--Looijenga's integral basis result~\cite[Lemma~2.1 and Remarks~2.2 and~2.9]{MR4398237},
using the identification~\eqref{equation:farb-looijenga-lattice}.
We give a direct proof.
\begin{lemma}
  \label{lemma:pentagons}
  The set~$\mathcal P$ has the following properties:
  \begin{enumerate}
    \item\label{item:pentagon-orbits} Its 12 elements form 2~$\alt_5$-orbits of size~6, interchanged by every odd permutation.
    \item\label{item:pentagon-basis} For either orbit~$\mathcal O\subseteq\mathcal P$, the 6 cycles~$(c_P)_{P\in\mathcal O}$ form a~$\mathbb Z$-basis of~$\bigwedge^2A$.
  \end{enumerate}
  Thus~$\alt_5$ permutes each basis up to sign, independently of the chosen orientations.
\end{lemma}

We will use these 2 pentagon bases to construct coordinates permuted up to inversion by~$\sym_5$,
enabling the comparison over~$\field(A^\vee)^{\sym_5}$ in~\cref{subsection:dual-root-lattice}.

\begin{proof}
  The stabilizer of a pentagon is dihedral of order~10.
  Its rotations are even, and each reflection is a product of 2 transpositions,
  so the stabilizer lies in~$\alt_5$.
  The~$\sym_5$-orbit therefore has size~12 and splits into 2~$\alt_5$-orbits of size~6, interchanged by odd permutations,
  proving~\textup{(\ref{item:pentagon-orbits})}.

  For~\textup{(\ref{item:pentagon-basis})}, orient the pentagon~$P=01234$ in this order,
  so~$c_P=e_{01}+e_{12}+e_{23}+e_{34}+e_{40}\in\bigwedge^2A$,
  and let~$L$ be the integral span of the 6 cycles from the orbit containing~$P$.
  For the even permutations~$\alpha\colonequals(04)\circ(23)$ and~$\beta\colonequals(124)$, we have
  \begin{equation}
    \label{equation:triangle-from-pentagons}
    c_P+\alpha(c_P)+\beta(c_P)=e_{12}+e_{24}+e_{41}.
  \end{equation}
  Hence~$L$ contains this triangle and, by~$\alt_5$-invariance, every oriented triangle.
  These generate~$\bigwedge^2A$ by~\cref{lemma:complementary-triangle-map}\textup{(\ref{item:triangle-image})},
  so~$L=\bigwedge^2A$.
  Its 6 generators therefore form a basis, since this lattice has rank~6.
  An odd permutation carries this basis to a basis from the other orbit.
\end{proof}

\begin{remark}
  \label{remark:farb-looijenga-pentagon-proof}
  Farb--Looijenga prove the result using~$E_o$~\cite[proof of Lemma~2.1]{MR4398237}.
  They use the irreducibility of~$E_o\otimes\mathbb Q$ as an~$\alt_5$-representation to count 6 antipodal pairs in the orbit of a pentagon cycle,
  and the same 3-pentagon identity to show that these span~$E_o$ integrally.
  The identification~\eqref{equation:farb-looijenga-lattice} transports their result to~$\bigwedge^2A$.
  The proof above counts the orbits from the dihedral stabilizer and works directly in~$\bigwedge^2U$.
\end{remark}

\paragraph{The comparison lattice}
Whilst we could find precedents in the literature for \eqref{equation:H},
the constructions of~$E$ in~\eqref{equation:E} and~$C$ in~\eqref{equation:comparison-lattice},
together with the explicit lattice and field comparisons developed below, seem to be new.

For a~$\sym_5$-lattice~$L$
we will write~$\overline{L}\colonequals L/2L$.
Since~$\bigwedge^2A$ is primitive in~$\bigwedge^2U$ by~\cref{lemma:cycles-and-cuts},
congruences modulo~2 between cycles can be checked coefficientwise with respect to~$(e_{ij})_{i<j}$.
The reduction of~$H$ is~$\sym_5$-equivariant,
because the sign in~\cref{lemma:complementary-triangle-map}\textup{(\ref{item:triangle-sign})} disappears modulo~2.
This allows us to define the \emph{pentagon extension lattice}
as the finite-index sublattice
\begin{equation}
  \label{equation:E}
  E\colonequals
  \left\{(b,c)\in\bigwedge^2U\oplus\bigwedge^2A\mid\overline{H(b)}=\overline{c}\right\}.
\end{equation}
The componentwise~$\sym_5$-action preserves~$E$,
since the reduction of~$H$ modulo~2 is~$\sym_5$-equivariant.
The lattice~$E$ has an interpretation in terms of the graph~$\mathrm K_5$,
but we have not found this interpretation to be useful in what follows,
and omit it from the discussion.

Let~$D$ be the~$\sym_5$-lattice defined by
\begin{equation}
  \label{equation:D}
  \begin{aligned}
    D&\colonequals(\bigwedge^2A)^{\oplus2},\\
    g(u,v)&\colonequals
    \begin{cases}
      (g(u),g(v)) & g\in\alt_5,\\
      (g(v),g(u)) & g\in\sym_5\setminus\alt_5.
    \end{cases}
  \end{aligned}
\end{equation}
The name of~$E$ is then explained by the following lemma,
as~\cref{lemma:pentagons} gives the quotient~$D$ a basis indexed by the 12 pentagons of~$\mathrm K_5$,
using one orbit in each component.
\begin{lemma}
  \label{lemma:pentagon-extension}
  We have a short exact sequence\footnote{%
    The sequence does not admit a~$\sym_5$-equivariant section.
    Indeed, put~$r\colonequals(01234)$ and orient the pentagon~$P=01234$ in this order.
    Such a section would give an~$r$-fixed lift~$(b,c_P)$ of~$(c_P,0)\in D$ with~$H(b)=c_P$.
    Since~$\partial(b)\in A$ is~$r$-fixed, its coordinates are equal and sum to~0,
    so~$\partial(b)=0$ and~$b$ is a cycle.
    Thus~\cref{lemma:complementary-triangle-map}\textup{(\ref{item:triangle-square})} gives~$H(c_P)=(H\circ H)(b)=5b$.
    But the coefficient of~$e_{01}$ in~$H(c_P)$ is~2 by~\eqref{equation:H},
    contradicting the integrality of~$b$.
  } of~$\sym_5$-lattices
  \begin{equation}
    \label{equation:exact}
    0\to A^\vee\overset{i}{\to}E\overset{\pi}{\to}D\to 0
  \end{equation}
  where
  \begin{equation}
    \label{equation:exact-inclusion}
    i\colon A^\vee\hookrightarrow E:\varphi\mapsto(\partial^\vee(\varphi),0),
  \end{equation}
  and
  \begin{equation}
    \label{equation:exact-projection}
    \pi\colon E\twoheadrightarrow D:(b,c)\mapsto\left( \frac{c+H(b)}{2},\frac{c-H(b)}{2} \right).
  \end{equation}
\end{lemma}

\begin{proof}
  The map~$i$ is an equivariant embedding by~\cref{lemma:cycles-and-cuts},
  and its image lies in~$E$ because~$H\circ\partial^\vee=0$ by~\cref{lemma:complementary-triangle-map}\textup{(\ref{item:triangle-kernel})}.

  The 2 components of~$\pi$ are integral cycles by the defining congruence of~$E$
  and the primitivity of the lattice~$\bigwedge^2A$ in~$\bigwedge^2U$.
  By~\cref{lemma:complementary-triangle-map}\textup{(\ref{item:triangle-sign})},
  the map~$\pi$ is equivariant for the stated action on~$D$.
  Given~$(u,v)\in D$, choose~$b$ with~$H(b)=u-v$ by the surjectivity of~$H$,
  and set~$c\colonequals u+v$.
  Then~$c-H(b)=2v$, so~$(b,c)\in E$ and~$\pi(b,c)=(u,v)$.

  Finally,~$\pi(b,c)=0$ is equivalent to~$c=0$ and~$H(b)=0$,
  so~$\ker\pi=\image i$.
\end{proof}

\begin{definition}
  \label{definition:comparison-lattice}
  The \emph{comparison lattice} is defined as
  \begin{equation}
    \label{equation:comparison-lattice}
    C\colonequals E\oplus(\bigwedge^2U\otimes\sgn).
  \end{equation}
\end{definition}

By construction, the lattice~$C$ has rank~26, as claimed in~\cref{theorem:comparison}.
Composing~$i$ with~$E\hookrightarrow C$ gives an embedding, which we also denote by~$i$:
\begin{equation}
  \label{equation:i}
  i\colon A^\vee\hookrightarrow C:\varphi\mapsto(\partial^\vee(\varphi),0;0).
\end{equation}
We will also construct a split embedding~$j\colon\bigwedge^2A\hookrightarrow C$
in~\cref{lemma:integral-splitting}.
It is for this splitting that the summand~$\bigwedge^2U\otimes\sgn$ is needed.
For~\cref{theorem:comparison}\textup{(\ref{item:comparison-cut})},
this summand contributes 10 coordinates permuted up to inversion,
which are handled by semilinear descent in~\cref{subsection:dual-root-lattice}.

\section{The invariant field of the comparison lattice}
\label{section:invariant-field}
We will prove~\cref{theorem:comparison} through 2 comparisons.
In~\cref{subsection:dual-root-lattice}, we use the pentagon bases from~\cref{lemma:pentagons}
to compare~$\field(C)^{\sym_5}$ with~$\field(A^\vee)^{\sym_5}$,
proving~\cref{theorem:comparison}\textup{(\ref{item:comparison-cut})}.
In~\cref{subsection:exterior-square}, we split~$\bigwedge^2A$ off~$C$ and construct coordinates on the complementary factor,
proving~\cref{theorem:comparison}\textup{(\ref{item:comparison-cycle})}.

In both cases, we need algebraically independent generators of~$\field(C)$ over~$\field(A^\vee)$ or~$\field(\bigwedge^2A)$
that are permuted up to inversion by~$\sym_5$, so that~\cref{lemma:semilinear-descent} applies.
The main step is to correct monomial generators by rational factors to obtain this transformation rule.

We recall the following consequence of the ``no-name lemma'',
stated as~\cite[Proposition~9.5.1]{MR2131760},
because we will apply it twice.
\begin{lemma}
  \label{lemma:semilinear-descent}
  Let a finite group~$G$ act faithfully on a field~$K$,
  and let~$F/K$ be a field extension generated by elements~$x_1,\ldots,x_r\in F$ that are algebraically independent over~$K$.
  Suppose that the action extends to~$F$ by field automorphisms,
  with~$\smash{g(x_i)=x_j^{\pm1}}$ for some~$j$ for every~$g\in G$ and~$i$.
  Then~$F^G$ is rational over~$\smash{K^G}$ of transcendence degree~$r$.
\end{lemma}
The conclusion can fail if one allows extra factors from~$K^\times$ in the transformation rule,
even when the action on~$K$ is faithful~\cite[Example~9.5.2]{MR2131760}.

\subsection{Comparison over the dual root lattice}
\label{subsection:dual-root-lattice}
We view~$\field(A^\vee)$ as a subfield of~$\field(E)$ and~$\field(C)$ using the embeddings~$i$ from~\eqref{equation:exact-inclusion} and~\eqref{equation:i}.
Choose the orbit containing~$01234$ for the first component of~$D$ and the other orbit for the second.
Explicitly, set~$p_P\colonequals(c_P,0)$ in the first orbit and~$p_P\colonequals(0,c_P)$ in the second.
By~\cref{lemma:pentagons} and the action on~$D$ defined in~\eqref{equation:D},
the family~$(p_P)_{P\in\mathcal P}$ is a basis of~$D$ permuted up to sign by~$\sym_5$.
Write~$\delta(g,P)\in\{\pm1\}$ for the sign defined by
\begin{equation}
  \label{equation:pentagon-basis-sign}
  g(p_P)=\delta(g,P)p_{gP}.
\end{equation}

\paragraph{Lifting a pentagon coordinate}
Orient the pentagon~$P=01234$ in this order and put
\begin{equation}
  \label{equation:standard-pentagon}
  c_P\colonequals e_{01}+e_{12}+e_{23}+e_{34}+e_{40}\in\bigwedge^2A
\end{equation}
and
\begin{equation}
  \label{equation:standard-pentagon-coordinate}
  p\colonequals(c_P,0)\in D.
\end{equation}
The stabilizer of~$\{\pm p\}$ is the dihedral group of order~10 from the proof of~\cref{lemma:pentagons},
generated by the rotation~$r(i)\colonequals i+1$ and the reflection~$s(i)\colonequals-i$, with indices modulo~5.
Both are even permutations, and~$r(p)=p$ and~$s(p)=-p$.
The stabilizer of~$p$ itself is the cyclic subgroup~$\langle r\rangle$ of order~5.

A monomial lift of~$p$ need not be fixed by~$r$ or inverted by~$s$.
The following lemma corrects it by a factor from~$\field(A^\vee)^\times$ so that its~$\sym_5$-translates give coordinates permuted up to inversion, as required by~\cref{lemma:semilinear-descent}.
\begin{lemma}
  \label{lemma:pentagon-coordinate}
  There exists an element~$\varphi_p\in\field(E)$ satisfying
  \begin{equation}
    \label{equation:pentagon-coordinate-action}
    r(\varphi_p)=\varphi_p,
    \qquad s(\varphi_p)=\varphi_p^{-1},
  \end{equation}
  such that~$\varphi_p/\chi^\ell\in\field(A^\vee)^\times$
  for every~$\ell\in E$ with~$\pi(\ell)=p$.
\end{lemma}

In the proof below,~$\mu$ is a monomial lift of~$5p$ obtained from~$H\circ H=5$ on~$\bigwedge^2A$,
while~$s(\eta)/\eta$ lifts~$-2p$.
Both are fixed by~$r$ and inverted by~$s$,
so~$\mu(s(\eta)/\eta)^2$ retains these transformation rules and lifts~$5p-4p=p$.

\begin{proof}
  Put~$b_0\colonequals e_{01}+e_{03}+e_{23}\in\bigwedge^2U$.
  By~\eqref{equation:H}, we have~$H(b_0)=c_P$,
  so~$\theta\colonequals\chi^{(b_0,c_P)}\in\field(E)$ is a monomial lift of~$p$.
  By~\cref{lemma:complementary-triangle-map}\textup{(\ref{item:triangle-square})},
  the pair~$(H(c_P),5c_P)$ also lies in~$E$ and has image~$5p$ under~$\pi$.
  Define
  \begin{equation}
    \label{equation:pentagon-lift-data}
    \eta\colonequals\sum_{j=0}^4r^j(\theta),
    \qquad\mu\colonequals\chi^{(H(c_P),5c_P)}
  \end{equation}
  and take
  \begin{equation}
    \label{equation:pentagon-lift}
    \varphi_p\colonequals\mu\left(\frac{s(\eta)}{\eta}\right)^2.
  \end{equation}
  The support of~$b_0$ has size~3, so its 5 rotations are distinct and~$\eta\ne0$ in every characteristic.
  All monomial exponents occurring in~$\eta/\theta$,~$s(\eta)\theta$, and~$\mu/\theta^5$ lie in~$\ker\pi=i(A^\vee)$.
  These elements therefore belong to~$\field(A^\vee)^\times$, so~$\varphi_p/\theta\in\field(A^\vee)^\times$.
  Any other lift~$\ell$ differs from~$(b_0,c_P)$ by an element of~$i(A^\vee)$,
  so~$\varphi_p/\chi^\ell\in\field(A^\vee)^\times$, as required.

  The rotation fixes~$\eta$ and~$\mu$, and the reflection inverts~$\mu$,
  since even permutations commute with~$H$ by~\cref{lemma:complementary-triangle-map}\textup{(\ref{item:triangle-sign})}.
  The relation~$s\circ r\circ s=r^{-1}$ shows that~$r$ also fixes~$s(\eta)$.
  The asserted identities now follow from the choice in~\eqref{equation:pentagon-lift}.
\end{proof}

We now use the~$\sym_5$-action to transport the coordinate from~\cref{lemma:pentagon-coordinate} to all 12 pentagons.
\begin{lemma}
  \label{lemma:dual-root-lattice-coordinates}
  There exist 12 elements~$\varphi_P\in\field(E)$, indexed by~$P\in\mathcal P$,
  algebraically independent over~$\field(A^\vee)$, such that
  \begin{equation}
    \label{equation:dual-root-lattice-coordinates}
    \field(E)=\field(A^\vee)(\varphi_P\mid P\in\mathcal P),
  \end{equation}
  and
  \begin{equation}
    \label{equation:pentagon-coordinate-transformation}
    g(\varphi_P)=\varphi_{gP}^{\delta(g,P)}
  \end{equation}
  for every~$g\in\sym_5$ and~$P\in\mathcal P$,
  with~$\delta(g,P)$ defined by~\eqref{equation:pentagon-basis-sign}.
\end{lemma}

\begin{proof}
  For each~$P\in\mathcal P$, choose~$g_P\in\sym_5$ with~$g_P(p)=p_P$,
  using transitivity and~$s(p)=-p$.
  Using~\cref{lemma:pentagon-coordinate}, put
  \begin{equation}
    \label{equation:transported-pentagon-coordinate}
    \varphi_P\colonequals g_P(\varphi_p).
  \end{equation}
  The identity~$r(\varphi_p)=\varphi_p$ makes this independent of the transporting permutation,
  since~$r$ generates the stabilizer of~$p$.
  This also gives the transformation rule when~$\delta(g,P)=1$.
  If~$\delta(g,P)=-1$, then~$(g\circ g_P)(p)=-p_{gP}=(g_{gP}\circ s)(p)$.
  Thus~$g\circ g_P\in(g_{gP}\circ s)\langle r\rangle$, and hence
  \begin{equation}
    \label{equation:negative-pentagon-coordinate}
    g(\varphi_P)=g_{gP}(s(\varphi_p))=\varphi_{gP}^{-1}.
  \end{equation}
  Choose~$\ell_P\in E$ with~$\pi(\ell_P)=p_P$.
  Each~$\varphi_P$ differs from~$\chi^{\ell_P}$ by a factor in~$\field(A^\vee)^\times$.
  By~\cref{lemma:pentagon-extension}, the~$\ell_P$, together with a basis of~$i(A^\vee)$, form a~$\mathbb Z$-basis of~$E$.
  Their monomials therefore freely generate~$\field(E)$ over~$\field(A^\vee)$,
  and rescaling them by elements of~$\field(A^\vee)^\times$ preserves this property.
\end{proof}

\paragraph{Descent}
For~$0\le i<j\le4$, put~$z_{ij}\colonequals\chi^{(0,0;e_{ij}\otimes1)}\in\field(C)$.
The definition of~$C$ in~\eqref{equation:comparison-lattice} and~\cref{lemma:dual-root-lattice-coordinates} give
\begin{equation}
  \label{equation:dual-root-lattice-generators}
  \field(C)=\field(A^\vee)(\varphi_P,z_{ij}\mid P\in\mathcal P,\ 0\le i<j\le4).
\end{equation}
By construction, these 22 generators are algebraically independent over~$\field(A^\vee)$ and permuted up to inversion by~$\sym_5$.
This allows us to obtain the following.
\begin{proof}[Proof of~\cref{theorem:comparison}\textup{(\ref{item:comparison-cut})}]
  The action of~$\sym_5$ on~$\field(A^\vee)$ is faithful:
  a permutation fixing every class of~$e_i$ in~$U/\mathbb Z(1,\ldots,1)$ fixes every vertex.
  Applying~\cref{lemma:semilinear-descent} to the 22 generators in~\eqref{equation:dual-root-lattice-generators}
  gives an isomorphism over~$\field(A^\vee)^{\sym_5}$
  \begin{equation}
    \label{equation:dual-root-lattice-invariants}
    \field(C)^{\sym_5}\cong\field(A^\vee)^{\sym_5}(v_1,\ldots,v_{22}),
  \end{equation}
  where the~$v_i$ are indeterminates over~$\field(A^\vee)^{\sym_5}$.
  The inclusion of the base field on the left is induced by~$i$ from~\eqref{equation:i}.
\end{proof}

\subsection{Comparison over the exterior square}
\label{subsection:exterior-square}
In~\cref{lemma:integral-splitting}, we split~$\bigwedge^2A$ off~$C$ as an integral~$\sym_5$-lattice.
In~\cref{lemma:exterior-square-coordinates}, we then construct 20 coordinates on the complementary factor that are permuted up to inversion,
allowing a second application of~\cref{lemma:semilinear-descent}.

\paragraph{Splitting off the exterior square}
Using~$H^+$ and~$H^-$ from~\eqref{equation:H-plus} and~\eqref{equation:H-minus}, define the equivariant morphisms
\begin{equation}
  \label{equation:comparison-retraction}
  \rho_C\colon C\to\bigwedge^2A:(b,c;a\otimes1)\mapsto2c+H^+(a\otimes1)
\end{equation}
and
\begin{equation}
  \label{equation:j}
  j\colon\bigwedge^2A\hookrightarrow C:\omega\mapsto(0,-2\omega;H^-(\omega)).
\end{equation}
By~\eqref{equation:H-plus-minus},
we have~$\rho_C\circ j=-4+H^+\circ H^-=1$ on~$\bigwedge^2A$.
Thus~$C=j(\bigwedge^2A)\oplus\ker\rho_C$ equivariantly.
The coefficients~$\pm2$ reflect the identity~$(H-2)\circ(H+2)=1$ on~$\bigwedge^2A$,
corresponding to the unit~$2+\sqrt5$ of~$\mathbb Z[\sqrt5]$.
Under the identification in~\cref{remark:farb-looijenga-comparison},
the operator~$2-H=1+2X=X\circ X\circ X$ is the fundamental unit discussed by Farb--Looijenga~\cite[discussion after Lemma~2.6 and Remark~4.2]{MR4398237}.

Using the notation for reduction modulo~2 introduced before~\eqref{equation:E}, define
\begin{equation}
  \label{equation:edge-incidence-map}
  M\colon\overline{\bigwedge^2U}\to\overline{\bigwedge^2U}:\overline e_{ij}\mapsto\sum_{\substack{k<l\\\{k,l\}\cap\{i,j\}\ne\varnothing}}\overline e_{kl}.
\end{equation}
The sum includes~$\overline e_{ij}$ itself.
By~\eqref{equation:triangle-square-direct}, the reduction of~$H\circ H$ agrees with~$M$ on~$\overline e_{34}$.
Both maps are~$\sym_5$-equivariant by~\cref{lemma:complementary-triangle-map}\textup{(\ref{item:triangle-sign})} and the definition of~$M$, so
\begin{equation}
  \label{equation:incidence-and-triangles}
  M(\overline b)=\overline{(H\circ H)(b)}.
\end{equation}
We identify the reductions of~$\bigwedge^2U\otimes\sgn$ and~$\bigwedge^2U$ by~$\overline{e_{ij}\otimes1}\mapsto\overline e_{ij}$;
this is~$\sym_5$-equivariant because the sign twist disappears modulo~2, as in the construction of~$E$ in~\eqref{equation:E}.
We define the finite-index sublattice
\begin{equation}
  \label{equation:parity-lattice}
  Q_M\colonequals
  \left\{(b,b'\otimes1)\in\bigwedge^2U\oplus(\bigwedge^2U\otimes\sgn)\mid\overline{b'}=M(\overline b)\right\}.
\end{equation}
Since~$M$ is~$\sym_5$-equivariant,
this is a~$\sym_5$-lattice of rank~20.

The remaining task is to identify~$\ker\rho_C$ with~$Q_M$.
For this, define the morphism
\begin{equation}
  \label{equation:integral-splitting}
  \Psi\colon C\to\bigwedge^2A\oplus Q_M:(b,c;a\otimes1)\mapsto(2c+H^+(a\otimes1);\ b,H^-(c)+2a\otimes1).
\end{equation}
This allows us to obtain the following identification.
\begin{lemma}
  \label{lemma:integral-splitting}
  The morphism~$\Psi$ is an isomorphism of~$\sym_5$-lattices.
\end{lemma}

Pulling back the first summand along~$\Psi$ recovers the split embedding~$j$ from~\eqref{equation:j}.

\begin{proof}
  The maps~$H^+$ and~$H^-$ in~\eqref{equation:H-plus} and~\eqref{equation:H-minus} make~$\Psi$ equivariant,
  with first component~$\rho_C$.
  Under the identification modulo~2 above,
  the congruence defining~$E$ gives~$\overline{H^-(c)+2a\otimes1}=M(\overline b)$ by~\eqref{equation:incidence-and-triangles},
  so~$\Psi$ indeed takes values in the given lattice.

  For~$(\omega;b,b'\otimes1)\in\bigwedge^2A\oplus Q_M$, define
  \begin{equation}
    \label{equation:integral-splitting-inverse}
    c\colonequals H^+(b'\otimes1)-2\omega,
    \qquad a\otimes1\colonequals\frac{b'\otimes1-H^-(c)}{2}.
  \end{equation}
  Indeed,~$c\in\bigwedge^2A$,
  and~$\overline{b'}=M(\overline b)$ implies~$\overline c=\overline{H(b)}$,
  since~$(H^+\circ H^-)(H(b))=5H(b)$ by~\eqref{equation:H-plus-minus}.
  Thus~$\overline{H^-(c)}=\overline{b'\otimes1}$, so~$a\in\bigwedge^2U$ and~$(b,c;a\otimes1)\in C$.
  Again using~$(H^+\circ H^-)(c)=5c$ from~\eqref{equation:H-plus-minus}, we obtain
  \begin{equation}
    \label{equation:integral-splitting-right-inverse}
    \begin{aligned}
      2c+H^+(a\otimes1)&=2c+\frac{H^+(b'\otimes1)-5c}{2}=\frac{H^+(b'\otimes1)-c}{2}=\omega,\\
      H^-(c)+2a\otimes1&=b'\otimes1.
    \end{aligned}
  \end{equation}
  Thus~$\Psi(b,c;a\otimes1)=(\omega;b,b'\otimes1)$.

  Conversely, starting with~$(b,c;a\otimes1)\in C$ and putting~$(\omega;b,b'\otimes1)=\Psi(b,c;a\otimes1)$ gives
  \begin{equation}
    \label{equation:integral-splitting-left-inverse}
    \begin{aligned}
      H^+(b'\otimes1)-2\omega&=5c+2H^+(a\otimes1)-2(2c+H^+(a\otimes1))=c,\\
      \frac{b'\otimes1-H^-(c)}{2}&=a\otimes1.
    \end{aligned}
  \end{equation}
  Hence~\eqref{equation:integral-splitting-inverse} recovers the original~$(b,c;a\otimes1)$ and defines~$\Psi^{-1}$.
\end{proof}

\paragraph{Coordinates and descent}
Now we will consider the ambient field~$\field(\bigwedge^2U\oplus(\bigwedge^2U\otimes\sgn))$, which contains~$\field(Q_M)$,
and we define, for~$0\le i<j\le4$, the monomials
\begin{equation}
  \label{equation:ambient-edge-coordinates}
  t_{ij}\colonequals\chi^{(e_{ij},0)},
  \qquad u_{ij}\colonequals\chi^{(0,e_{ij}\otimes1)}.
\end{equation}
We extend the notation by~$t_{ji}=t_{ij}^{-1}$ and~$u_{ji}=u_{ij}^{-1}$.
The monomials~$t_{ij}u_{ij}$ and~$t_{ij}u_{ij}^{-1}$ are permuted up to inversion by~$\sym_5$,
but their exponents do not lie in~$Q_M$, so we cannot apply~\cref{lemma:semilinear-descent} just yet.
We correct their parities using the functions
\begin{equation}
  \label{equation:vertex-functions}
  h_i\colonequals\prod_{j\ne i}(u_{ij}+u_{ij}^{-1}),
  \qquad 0\le i\le4,
\end{equation}
and put
\begin{equation}
  \label{equation:exterior-square-coordinates}
  x_{ij}\colonequals t_{ij}u_{ij}\frac{h_j}{h_i},
  \qquad y_{ij}\colonequals t_{ij}u_{ij}^{-1}\frac{h_j}{h_i}.
\end{equation}
Each~$h_i$ has 4 factors, and the common factor~$u_{ij}+u_{ij}^{-1}$ cancels in~$h_j/h_i$.
We extend the notation by~$x_{ji}=x_{ij}^{-1}$ and~$y_{ji}=y_{ij}^{-1}$.
The following lemma verifies that~$x_{ij},y_{ij}$ give the required coordinates.
\begin{lemma}
  \label{lemma:exterior-square-coordinates}
  The 20 elements~$x_{ij},y_{ij}\in\field(\bigwedge^2U\oplus(\bigwedge^2U\otimes\sgn))$ defined in~\eqref{equation:exterior-square-coordinates},
  for~$0\le i<j\le4$, belong to~$\field(Q_M)$,
  are algebraically independent over~$\field$, and generate~$\field(Q_M)$.
  Their transformation rule is
  \begin{equation}
    \label{equation:exterior-square-coordinate-action}
    g(x_{ij},y_{ij})=
    \begin{cases}
      (x_{g(i)g(j)},y_{g(i)g(j)}) & g\in\alt_5,\\
      (y_{g(i)g(j)},x_{g(i)g(j)}) & g\in\sym_5\setminus\alt_5.
    \end{cases}
  \end{equation}
\end{lemma}

\begin{proof}
  Define
  \begin{equation}
    \label{equation:parity-monomials}
    d_{ij}\colonequals u_{ij}^2,
    \qquad V_{ij}\colonequals t_{ij}\prod_{\substack{k<l\\\{k,l\}\cap\{i,j\}\ne\varnothing}}u_{kl}
  \end{equation}
  for~$0\le i<j\le4$.
  Projection of~$Q_M$ onto its first component has kernel~$0\oplus2(\bigwedge^2U\otimes\sgn)$.
  The exponents of the~$d_{ij}$ form a basis of this kernel,
  while those of the~$V_{ij}$ lift the basis~$(e_{ij})_{i<j}$ of~$\bigwedge^2U$ to~$Q_M$.
  The 20 monomials~$d_{ij},V_{ij}$, for~$0\le i<j\le4$, therefore freely generate~$\field(Q_M)$.

  For~$k<l$, write~$u_{kl}+u_{kl}^{-1}=u_{kl}^{-1}(1+d_{kl})$.
  Cancelling the factor~$u_{ij}+u_{ij}^{-1}$ in~$h_j/h_i$ gives
  \begin{equation}
    \label{equation:exterior-square-coordinate-recovery}
    \frac{x_{ij}}{y_{ij}}=d_{ij},
    \qquad\frac{x_{ij}}{V_{ij}}\in\field(d_{kl}\mid0\le k<l\le4)^\times.
  \end{equation}
  Hence~$x_{ij},y_{ij}\in\field(Q_M)$.
  Their ratios recover all~$d_{ij}$, after which the second relation recovers all~$V_{ij}$.
  Thus they generate~$\field(Q_M)$ and are algebraically independent.

  Inversion fixes~$u_{kl}+u_{kl}^{-1}$, so~$g(h_i)=h_{g(i)}$.
  Even permutations relabel~$t_{ij}$ and~$u_{ij}$,
  while odd permutations also invert~$u_{ij}$.
  The transformation rule follows from~\eqref{equation:exterior-square-coordinates}.
\end{proof}

Using~$j$ from~\eqref{equation:j}, we view~$\field(\bigwedge^2A)$ as a subfield of~$\field(C)$.
By~\cref{lemma:integral-splitting,lemma:exterior-square-coordinates}, we have
\begin{equation}
  \label{equation:exterior-square-generators}
  \field(C)=\field(\bigwedge^2A)(x_{ij},y_{ij}\mid0\le i<j\le4).
\end{equation}
By construction, these 20 generators are algebraically independent over~$\field(\bigwedge^2A)$
and permuted up to inversion by~$\sym_5$.
This allows us to obtain the following.
\begin{proof}[Proof of~\cref{theorem:comparison}\textup{(\ref{item:comparison-cycle})}]
  The action of~$\sym_5$ on~$\field(\bigwedge^2A)$ is faithful:
  a permutation acting trivially on~$\bigwedge^2A$ fixes every~$e_{ij}+e_{jk}+e_{ki}$,
  hence every 3-element subset of~$\{0,\ldots,4\}$ and therefore every index.
  Applying~\cref{lemma:semilinear-descent} to the 20 generators in~\eqref{equation:exterior-square-generators}
  gives an isomorphism over~$\field(\bigwedge^2A)^{\sym_5}$
  \begin{equation}
    \label{equation:exterior-square-invariants}
    \field(C)^{\sym_5}\cong\field(\bigwedge^2A)^{\sym_5}(u_1,\ldots,u_{20}),
  \end{equation}
  where the~$u_i$ are indeterminates over~$\field(\bigwedge^2A)^{\sym_5}$.
  The inclusion of the base field on the left is induced by~$j$ from~\eqref{equation:j}.
\end{proof}

\section{Remarks}
\label{section:remarks}
We end the paper with the following remarks.

\paragraph{The case~$n=7$}
\label{paragraph:degree-seven}
The reductions recalled in~\cref{section:setup} also prove stable rationality of~$\mathrm{Z}(7)$,
as in Bessenrodt--Le Bruyn~\cite[Theorem~1]{MR1094051}.
Our construction of the comparison lattice~$C$ uses the complementary-triangle map~$H$ defined in~\eqref{equation:H} for~$n=5$.
Its restriction to~$\bigwedge^2A_4\otimes\mathbb Q$ is invertible and is conjugate to its negative by odd permutations,
by~\cref{lemma:complementary-triangle-map}\textup{(\ref{item:triangle-sign})} and~\textup{(\ref{item:triangle-square})}.

An analogous operator cannot exist on~$\bigwedge^2A_6\otimes\mathbb Q$:
its dimension~15 is odd, so conjugacy to its negative would force its determinant to vanish.
Our construction of~$C$ therefore does not extend directly to degree~7.

\paragraph{Alternating invariants}
\label{paragraph:alternating-invariants}
Recall that in the introduction of~\cite{MR1790337},
Lemire--Lorenz ask whether~$\field(\bigwedge^2A_{n-1})^{\sym_n}$ is rational over~$\field$.
\Cref{theorem:main} leaves this question open for~$n=5$.
Together with~\eqref{equation:exterior-square-reduction},
it shows that~$\field(\bigwedge^2A_4)^{\sym_5}$ becomes rational after adjoining 20 variables,
without establishing rationality of the invariant field itself.

The pentagon bases from~\cref{lemma:pentagons} give the following related observation for~$n=5$.

\begin{proposition}
  \label{proposition:alternating-cycle-invariants}
  Let~$\field$ be a field containing~$\sqrt5$ with~$\operatorname{char}(\field)\notin\{2,3,5\}$.
  The field~$\field(\bigwedge^2 A_4)^{\alt_5}$ is rational over~$\field$ of transcendence degree~6.
\end{proposition}

\begin{proof}
  Choose one pentagon orbit from~\cref{lemma:pentagons}.
  Its monomials~$z_P\colonequals\chi^{c_P}$ freely generate~$\field(\bigwedge^2A)$,
  and~$\alt_5$ permutes them up to inversion.
  Put
  \begin{equation}
    \label{equation:alternating-linear-coordinates}
    y_P\colonequals\frac{z_P-1}{z_P+1}.
  \end{equation}
  Since~$\operatorname{char}(\field)\ne2$, this is a birational change of coordinates.
  Inversion becomes negation, so the action on the~$y_P$ is the signed permutation representation~$V\colonequals\field\otimes_{\mathbb Z}\bigwedge^2A$.
  The signed permutation basis identifies~$V$ with its dual,
  so~$\field(\bigwedge^2A)$ is equivariantly isomorphic to the function field of~$V$.

  By~\cref{lemma:complementary-triangle-map}, the operator~$H$ commutes with~$\alt_5$ and satisfies~$H\circ H=5\identity_V$.
  Since~$\sqrt5\in\field$ and~$\operatorname{char}(\field)\notin\{2,5\}$,
  the~$\pm\sqrt5$ eigenspaces of~$H$ give~$V=V_+\oplus V_-$.
  Odd permutations exchange these eigenspaces, so each has dimension~3.
  Each pentagon has an even reflection reversing its orientation, so~$V^{\alt_5}=0$.
  Since~$\alt_5$ is simple and nonabelian, its action on~$\mathbb P(V_+)$ is faithful,
  hence free on a dense open subset.

  Adjoining~$-\identity_{V_+}$ to the image of~$\alt_5$ in~$\mathrm{GL}(V_+)$ gives~$H_3$,
  generated by the reflections~$v\mapsto-\iota(v)$ for involutions~$\iota\in\alt_5$.
  Since~$\operatorname{char}(\field)\nmid120$,
  Chevalley--Shephard--Todd~\cite[Th\'eor\`eme~1]{MR0234953} gives basic invariants~$f_2,f_6,f_{10}$
  of degrees~$2,6,10$~\cite[Table~VII, no.~23]{MR0059914};
  hence~$\field(\mathbb P(V_+))^{\alt_5}=\field(f_6/f_2^3,f_{10}/f_2^5)$.

  The rank-4~$\alt_5$-equivariant vector bundle~$\mathcal O_{\mathbb P(V_+)}(-1)\oplus(V_-\otimes_\field\mathcal O_{\mathbb P(V_+)})$
  has fibre~$\ell\oplus V_-$ over~$\ell\in\mathbb P(V_+)$ and total space birational to~$V$.
  Over the free locus it descends to the quotient,
  so semilinear descent~\cite[Lemma~9.4.1]{MR2131760} gives
  \begin{equation}
    \label{equation:alternating-vector-bundle-descent}
    \field(\bigwedge^2A)^{\alt_5}
    \cong\field(\mathbb P(V_+))^{\alt_5}(t_1,\ldots,t_4),
  \end{equation}
  with the~$t_i$ indeterminates over the invariant field.
  This proves rationality and the asserted transcendence degree.
\end{proof}

\paragraph{Comparison with the Formanek--Procesi lattice}
\label{paragraph:formanek-procesi-lattice}
The Formanek--Procesi presentation~\eqref{equation:tensor-square-presentation}
and the proof of~\cref{theorem:main} give a~$\field$-isomorphism
\begin{equation}
  \label{equation:formanek-procesi-field-comparison}
  \field(A^{\otimes2}\oplus U^{\oplus2})^{\sym_5}\cong\field(C)^{\sym_5}.
\end{equation}
Both~$A^{\otimes2}\oplus U^{\oplus2}$ and our comparison lattice~$C$ from~\eqref{equation:comparison-lattice} have rank~26,
but their~$\sym_5$-fixed subspaces after tensoring with~$\mathbb Q$ have dimensions~3 and~0, respectively:
\begin{itemize}
  \item For~$A^{\otimes2}\oplus U^{\oplus2}$, each copy of~$U$ contributes a 1-dimensional fixed subspace,
    as does~$A^{\otimes2}\otimes\mathbb Q$, since~$A\otimes\mathbb Q$ is absolutely irreducible and self-dual.
  \item For~$C$, the congruence defining~$E$ disappears after tensoring with~$\mathbb Q$,
    so~$C\otimes\mathbb Q$ is the rationalization of~$\bigwedge^2U\oplus\bigwedge^2A\oplus(\bigwedge^2U\otimes\sgn)$.
    For each~$i<j$, the transposition~$(ij)$ negates~$e_{ij}$,
    while a transposition of 2 indices outside~$\{i,j\}$ negates~$e_{ij}\otimes1$.
    Hence~$\bigwedge^2U\otimes\mathbb Q$ and~$(\bigwedge^2U\otimes\sgn)\otimes\mathbb Q$ have no nonzero fixed vectors,
    and the same holds for the subspace~$\bigwedge^2A\otimes\mathbb Q$ of the first.
\end{itemize}

This gives us the following.
\begin{lemma}
  \label{lemma:comparison-lattices-distinct}
  The~$\sym_5$-lattices~$C$ and~$A^{\otimes2}\oplus U^{\oplus2}$ are not isomorphic, even after tensoring with~$\mathbb Q$.
\end{lemma}

An equivariant lattice map with image of finite index would become an isomorphism over~$\mathbb Q$,
so~\eqref{equation:formanek-procesi-field-comparison} cannot be induced by such a map in either direction,
in particular by an equivariant lattice isomorphism.
Thus this invariant-field isomorphism does not arise from an~$\sym_5$-equivariant monomial change of coordinates.

\renewcommand*{\bibfont}{\small}
\printbibliography

\emph{Pieter Belmans}, \url{p.belmans@uu.nl} \\
Mathematical Institute, Utrecht University, Budapestlaan 6, 3584CD Utrecht, Netherlands

\end{document}